\documentclass[11pt,a4paper]{amsart}
\usepackage[margin=26.5mm,top=27.5mm,bottom=28mm,headheight=14pt]{geometry}
\usepackage[T1]{fontenc}
\usepackage{lmodern,amssymb,mathtools}
\usepackage[expansion=false]{microtype}
\usepackage{enumitem,needspace}
\usepackage[hidelinks,pdfusetitle]{hyperref}

\newtheorem{theorem}{Theorem}
\newtheorem{lemma}[theorem]{Lemma}
\newtheorem{claim}{Claim}[section]
\newtheorem{corollary}[theorem]{Corollary}
\newcommand{\whitept}{\mathsf{W}}
\newcommand{\redpt}{\mathsf{R}}
\newcommand{\AG}{\mathrm{AG}}
\newcommand{\F}{\mathcal F}
\newcommand{\LL}{\mathcal L}
\newcommand{\D}{\mathcal D}
\newcommand{\FF}{\mathbb F}
\newcommand{\PG}{\mathrm{PG}}
\newcommand{\Z}{\mathbb Z}
\newcommand{\eps}{\varepsilon}
\newcommand{\doi}[2]{\href{https://doi.org/#1}{#2}}
\setlist[enumerate]{label=\textup{(\roman*)},leftmargin=2.3em,
  topsep=.35em,itemsep=.25em,parsep=0pt}
\allowdisplaybreaks[1]
\title[Unextendable intersecting families]{A quadratic upper bound for the minimum size of an
unextendable intersecting family}

\author{J\'anos Bar\'at}\thanks{The first author was supported by ERC Advanced Grants ``GeoScape'', no.~882971 and \mbox{``ERMiD''}, no.~101054936.}
\address{University of Pannonia, Department of Mathematics}
\email{barat@mik.uni-pannon.hu}

\author{Bal\'azs Patk\'os}
\address{HUN-REN Alfr\'ed R\'enyi Institute of Mathematics, Department of Computer Science and Information Theory, Budapest University of Technology and Economics} 
\email{patkos@renyi.hu}

\begin{document}
\begin{abstract}
Let $m(k)$ be the minimum size of a $k$-uniform intersecting family
whose only transversals of size at most $k$ are its members.
We prove that $m(k)<3k^2/4$ for every sufficiently large integer $k$.
More precisely, we construct such a family of size $3q^2$, where $q$
is a prime with $k-2q=\Theta(k^{11/20})$.
\end{abstract}
\maketitle

\section{Introduction}
A family $\F$ of sets is \emph{intersecting} if any two of its members
have nonempty intersection. A family of $k$-element sets is called
\emph{$k$-uniform}. An intersecting $k$-uniform family, also called a
\emph{$k$-clique}, is \emph{maximal} if no further $k$-set can be added
to it while preserving the intersection property.

One may ask for the minimum or maximum size of a maximal $k$-clique.
In the restricted setting, we fix a finite ground set $X$ and allow only
$k$-subsets of $X$ to be added. In this setting, the celebrated theorem
of Erd\H{o}s, Ko and Rado~\cite{EKR} implies that the maximum is
$\binom{|X|-1}{k-1}$ whenever $|X|\ge 2k$. In the unrestricted setting,
the new $k$-set may also contain points outside the ground set.
Throughout this paper, maximality is understood in the unrestricted
sense, and we call such maximal families \emph{unextendable}.

A \emph{transversal} of $\F$ is a set meeting every member of $\F$.
The \emph{transversal number} $\tau(\F)$ is the minimum size of a
transversal of $\F$. A $k$-uniform family $\F$ is an unextendable
intersecting family if and only if
\begin{equation}\label{eq:def}
     \{T: |T|\le k,\ T\cap F\ne\varnothing\text{ for all }F\in\F\}=\F .
\end{equation}
Indeed, a transversal of size less than $k$ can be enlarged to a new
$k$-set by adding fresh points, and any transversal of size $k$ outside
$\F$ can itself be added. Conversely, \eqref{eq:def} implies that every
member of $\F$ meets every other member and that no further $k$-set can
be added. In particular, every unextendable $k$-clique has transversal
number $k$.

Let $m(k)$ and $M(k)$ denote the minimum and maximum sizes, respectively,
of an unextendable $k$-clique. Erd\H{o}s and Lov\'asz~\cite{EL} studied
the corresponding extremal problems for $k$-cliques with transversal
number $k$. The two maxima coincide. Indeed, adding a $k$-set that meets
every member preserves the condition $\tau(\F)=k$, since the transversal
number cannot decrease and every member is a transversal.

Erd\H{o}s and Lov\'asz~\cite{EL} proved that $M(k)\le k^k$.
For subsequent improvements to the upper and lower bounds,
see, for instance,~\cite{Tuza,FOT,AR,Frankl}.
Zakharov~\cite{Zak} proved that
$M(k)\le k^k\exp(-k^{1/2+o(1)})$.
Recently, Frankl, Wang, Yang and Zhang~\cite[Theorem~1.5]{FWYZ}
constructed families showing that
\[
             M(k)\ge k^k\exp\bigl(-50\sqrt{k\log k}\bigr)
\]
for all sufficiently large $k$. Together these results give
$M(k)=k^k\exp(-k^{1/2+o(1)})$.

For the minimum, let $m_\tau(k)$ denote the minimum size of a
$k$-clique $\F$ with $\tau(\F)=k$. By Erd\H{o}s and
Lov\'asz~\cite[Theorem~10]{EL} and the observation above,
\[
               \frac{8}{3}k-3\le m_\tau(k)\le m(k).
\]
Kahn~\cite{Kahn} proved that $m_\tau(k)=O(k)$.
Recently, Sivashankar~\cite{Siv} improved the lower bound to
\[
            m_\tau(k)\ge
            \left(\frac{41-\sqrt{19}}{12}-o(1)\right)k.
\]

In this paper we study upper bounds on $m(k)$. The lines of a projective
plane of order $k-1$ give $m(k)\le k^2-k+1$ whenever such a plane exists.
F\"uredi~\cite{Fur} proved that $m(2q)\le 3q^2$ whenever there is a
projective plane of order $q$. Boros, F\"uredi and Kahn~\cite{BFK}
proved that $m(k)\le k^2/2+5k+o(k)$ when $k-1$ is a prime power.
For arbitrary $k$, Blokhuis~\cite{Blo} proved that $m(k)\le k^5$.
Using the prime gap estimate of Baker, Harman and Pintz~\cite{BHP}
in Blokhuis's argument yields $m(k)=O(k^{80/19})$.
The main result of this paper answers a question of
F\"uredi~\cite[p.~283]{Fur} in the affirmative by showing that
$m(k)=O(k^2)$.

\begin{theorem}\label{thm:main}
For every sufficiently large integer $k$ there is a $k$-uniform
unextendable intersecting family of size $3q^2$, where $q$ is a prime
satisfying $k-2q=\Theta(k^{11/20})$. In particular, $m(k)<3k^2/4$
for all sufficiently large $k$, and $m(k)=O(k^2)$.
\end{theorem}

F\"uredi's original construction starts with three disjoint copies of the affine plane of order~$q$.
For a type $i\in\Z/3\Z$, a $(2q)$-set of the construction is the union of a non-vertical line (a graph) $\ell$ in the $i$th copy and a vertical line (column) $g(\ell)$ in the $(i+1)$st copy in such a way that $g(\ell)=g(\ell')$ if and only if $\ell,\ell'$ are parallel. Then sets of different types intersect as every line intersects every column in the same copy of the affine plane, while sets of the same type intersect either because they are not parallel or because they are assigned the same column. The maximality of the construction follows from the stability of smallest transversals of the lines of the affine plane.

The idea of the construction for Theorem~\ref{thm:main} is to choose a
prime $q$ close to $k/2$ and delete the same $2b$ columns from each of
the three copies of the affine plane in F\"uredi's construction. We reassign
the slopes to the remaining columns so that each column is assigned
one or two slopes.
In each remaining column we identify $2b$ disjoint pairs of points.
We choose the set $E$ of points to be paired so that a stability
property of the original plane survives these identifications.
The graph and column now have $q-2b$ points each. To restore the lost intersections
and obtain sets of size $k$, we add $k-2q+4b$ points to each member.
The additional points come from arrays with the following property.
If a set no larger than one entry meets almost all entries of a row
and almost all entries of a column, it must be the entry at their
intersection.

Section~\ref{sec:prelim} contains the stability theorem of Sz\H{o}nyi
and Weiner~\cite{SW,SW2}, the number-theoretic results used to choose
the parameters, and the probability estimates used in the proofs.
We state Lemma~\ref{lem:repeat} on arrays
and Lemma~\ref{lem:weight} on the choice of $E$.
In Section~\ref{sec:family} we give the construction and prove
Theorem~\ref{thm:main}. We prove Lemma~\ref{lem:repeat} in
Section~\ref{sec:array} and Lemma~\ref{lem:weight} in Section~\ref{sec:weight}.

\bigskip

\noindent \textbf{AI Declaration}. The construction in the manuscript was found by ChatGPT 6.3Astra. The authors verified, rearranged, and partly rewrote the proof.

\section{Preliminaries}\label{sec:prelim}

Throughout, $\log$ denotes the natural logarithm. For a prime power $q$, let
$\FF_q$ be the field of order $q$. The points and lines of the projective
plane $\PG(2,q)$ are the one- and two-dimensional subspaces of
$\FF_q^3$, respectively, with incidence given by inclusion. In homogeneous
coordinates a point is written $[X:Y:Z]$ and a line has equation
$\alpha X+\beta Y+\gamma Z=0$. Both triples are nonzero and are taken
up to multiplication by a nonzero scalar. There are $q^2+q+1$ points
and as many lines. Each line contains $q+1$ points and each point lies
on $q+1$ lines. Two distinct points determine a unique line, and two
distinct lines meet in a unique point.

Deleting the line at infinity $Z=0$ and its points gives the affine
plane $\AG(2,q)$. We identify $[x:y:1]$ with $(x,y)\in\FF_q^2$.
Its lines are the $q$ vertical lines $x=z$, called \emph{columns},
and the $q^2$ nonvertical lines $y=ax+d$. Each has $q$ points.
The $q$ lines of any fixed slope form a parallel class, as do the
columns. Lines from distinct classes meet in exactly one affine point.
In the description of F\"uredi's construction in the introduction,
$\ell$ ranges over the nonvertical lines, and the map $g$ assigns
a distinct column to each of their $q$ parallel classes.

For $\lambda=(a,d)\in\FF_q^2$ write
\[
  e_x(\lambda)=ax+d,\qquad
  \ell(\lambda)=\{(x,e_x(\lambda)):x\in\FF_q\}.
\]
We regard $\lambda$ as a point of a second affine plane, the
\emph{parameter plane}. Its lines are
\[
  \Lambda_a=\{(a,d):d\in\FF_q\},\qquad
  \Lambda_{z,w}=\{\lambda:e_z(\lambda)=w\}
               =\{(a,w-za):a\in\FF_q\}.
\]
Thus $\Lambda_a$ parametrizes the lines of slope $a$, whereas
$\Lambda_{z,w}$ parametrizes the nonvertical lines through $(z,w)$.
For $S\subseteq\FF_q$ let $\D(S)$ denote the family of all $q|S|$
affine lines with slope in $S$.

A \emph{$0$-secant} of a point set is a line disjoint from it.
We use the following stability theorem in the case of prime order.

\begin{theorem}[Sz\H{o}nyi and Weiner {\cite[Theorem~2.4]{SW}},
  see also {\cite[Result~1.4]{SW2}}]\label{thm:sw}
Let $q$ be prime and let $X\subseteq\PG(2,q)$ have size at most
$\frac32(q+1)-\beta$, where $\beta>0$. If the number $\delta$ of
$0$-secants of $X$ satisfies $\delta<2(\beta+1)^2/9$, then some line
contains at least $q-2\delta/(q+1)$ points of $X$.
\end{theorem}

\begin{corollary}\label{cor:affine}
Let $q$ tend to infinity through the primes. If $X\subseteq\FF_q^2$
has size $q+o(q)$ and misses $o(q^2)$ nonvertical affine lines, then
there is an affine line $\ell$ such that
\begin{equation}\label{eq:stability}
                 |X\cap\ell|=q-o(q),\qquad |X\setminus\ell|=o(q).
\end{equation}
\end{corollary}

\begin{proof}
View $X$ as a subset of $\PG(2,q)$. The $q$ columns and the line
at infinity contribute at most $q+1$ further $0$-secants, so
$\delta=o(q^2)$. With $\beta=\frac32(q+1)-|X|=q/2+o(q)$, the
threshold in Theorem~\ref{thm:sw} is $(1/18+o(1))q^2$.
Hence some projective line contains at least $q-2\delta/(q+1)=q-o(q)$
points of $X$. Since $X$ has no points at infinity, the affine part
of this line has the required properties.
\end{proof}

We next choose the orders of the planes. The large affine plane must
have prime order for Corollary~\ref{cor:affine} to apply. For the
smaller projective planes it suffices to use prime powers.

\begin{theorem}[Baker, Harman and Pintz {\cite[Theorem~1]{BHP}}]\label{thm:bhp}
For every sufficiently large real $x$, the interval $[x-x^{0.525},x]$
contains a prime.
\end{theorem}

\begin{theorem}[Bertrand's postulate]\label{thm:bertrand}
For each integer $n>1$ there is a prime in $(n,2n)$.
\end{theorem}

\begin{theorem}[Matom\"aki, Maynard and Shao {\cite[Theorem~1.1]{MMS}}]\label{thm:mms}
For every fixed $\theta>11/20$, every sufficiently large odd integer
$N$ is a sum of three primes $p_1,p_2,p_3$ satisfying
$|p_j-N/3|\le N^\theta$ for $j=1,2,3$.
\end{theorem}

\begin{lemma}\label{lem:orders}
For every sufficiently large integer $k$ one can choose a prime $q$,
an integer $b$ and prime powers $r_\nu,s_\nu$ for $1\le\nu\le b$ such
that, writing $D=k-2q$ and $t=q^{2/5}$, we have
\begin{equation}\label{eq:orders}
   D=\sum_{\nu=1}^b(r_\nu+s_\nu-4),\qquad
   r_\nu,s_\nu\in[t,4t],\qquad
   D=\Theta(q^{11/20}),\qquad b=\Theta(q^{3/20}).
\end{equation}
\end{lemma}

\begin{proof}
Put $x=k/2-k^{11/20}$. By Theorem~\ref{thm:bhp}
there is a prime $q\in[x-x^{0.525},x]$. Hence $q\sim k/2$ and
\[
             2k^{11/20}\le D\le 2k^{11/20}+2x^{0.525}.
\]
Choose a prime power $r_0\in[t,2t]$ of parity opposite to that of $D$.
For even $D$ we take an odd prime by Theorem~\ref{thm:bertrand} with $n=\lfloor t\rfloor$, and for
odd $D$ we take a power of two. Let $a$ be the largest positive odd
integer with $D-a(r_0-2)\ge5t$. Such an $a$ exists since $D/t\to\infty$.
As $a$ is odd, we have
\[
      N:=D-a(r_0-2)+6\equiv D-r_0\equiv1\pmod{2}.
\]
Maximality of $a$ gives $5t+6\le N<5t+2(r_0-2)+6\le9t+2$.
By Theorem~\ref{thm:mms} with
exponent $3/5>11/20$, we may write $N=p_1+p_2+p_3$ with primes
satisfying $|p_j-N/3|\le N^{3/5}$. All three belong to $[t,4t]$
for $t$ sufficiently large.

Partition the $a$ copies of $r_0$ and the three primes into
$b=(a+3)/2$ pairs. Their contributions sum to
$a(r_0-2)+\sum_{j=1}^3(p_j-2)=D$. Each pair contributes $\Theta(t)$,
so $b=\Theta(D/t)=\Theta(q^{3/20})$.
\end{proof}

The proofs in Sections~\ref{sec:array} and~\ref{sec:weight} use the
following binomial tail bounds. We state them for independent indicators
whose success probabilities need not be equal.

\begin{lemma}[Chernoff bounds]\label{lem:tail}
Let $Y$ be a sum of independent Bernoulli random variables with
$\mu=\mathbb E Y>0$. Then
\begin{align}
 \Pr\bigl(Y\le (1-\eta)\mu\bigr)&\le \exp(-\eta^2\mu/2)
          &&(0<\eta<1),\label{eq:low}\\
 \Pr(Y\ge h)&\le e^{-\mu}(e\mu/h)^h\le (e\mu/h)^h
          &&(h\ge\mu).\label{eq:high}
\end{align}
\end{lemma}

The following lemma contains everything about arrays needed in
Section~\ref{sec:family}. Think of an entry as a set meeting every
entry in its row and column. The key assertion is the converse with
a margin for error. Even if we allow a few misses in each direction,
the entry at the intersection is the unique set of its size or smaller
that meets the remaining entries. We also need bounds on how often
a single point occurs, both globally and along certain affine lines.

We count entries by position, including repetitions. A set
\emph{misses} an entry if it is disjoint from it.
In Section~\ref{sec:array} we first construct a smaller array from
projective planes and then repeat its rows and columns at random.

\begin{lemma}\label{lem:repeat}
Let $q$ be a sufficiently large prime power, $t=q^{2/5}$, and
$r,s\in[t,4t]$ prime powers. There is an array
$(B(u,v))_{(u,v)\in\FF_q^2}$ of sets satisfying the following conditions.
\begin{enumerate}
\item Every entry has size $r+s$, and two entries in a common row
or column intersect.
\item Each point belongs to $O(q^{4/5})$ entries in the array and to
at most $40$ entries on any affine line on which both coordinates vary.
\item For every $(u_0,v_0)\in\FF_q^2$, if $|Z|\le r+s$ and $Z$ misses
at most $\gamma q/t$ entries on each of $u=u_0$ and $v=v_0$, then
$Z=B(u_0,v_0)$.
\end{enumerate}
Here $\gamma>0$ and the implicit constant in \textup{(ii)} are absolute.
\end{lemma}

We turn to the points that will be paired in the retained columns.
Recall that $\D(S)$ consists of all affine lines with slope in $S$.
For $E,X\subseteq\FF_q^2$ put
\[
                   \omega_E(X)=|X|-\tfrac34|X\cap E|.
\]
A pair of points in $E$ has total weight $1/2$. Consequently, if $X$
is the inverse image of a set of $n$ points after the identifications
and contains $d$ complete pairs, then $\omega_E(X)=n-d/2$.
The next lemma will therefore bound both the size of a transversal
in a grid and the number of its points that arise from pairs.

\begin{lemma}\label{lem:weight}
Fix $K>0$. For every sufficiently large prime power $q$, every
integer $1\le b\le Kq^{3/20}$ and every $P\subseteq\FF_q$ of
size $q-2b$, one can choose $E\subseteq P\times\FF_q$ with exactly $4b$
points in each column indexed by $P$ so that the following hold.
\begin{enumerate}
\item Each nonvertical line contains at most $q^{1/3}$ points of $E$.
\item For any $S\subseteq\FF_q$ and $X\subseteq\FF_q^2$ with
$|S|=\Omega(q)$ and $|X|\le3q$, if $X$ misses $o(q^2)$ lines of
$\D(S)$, then
\begin{equation}\label{eq:weight}
                         \omega_E(X)\ge q-o(q).
\end{equation}
\end{enumerate}
In \textup{(ii)} both $S$ and $X$ may depend on $E$. The conclusion
holds along every sequence of the chosen sets $E$ with $q\to\infty$.
\end{lemma}

\section{The construction and the proof of Theorem~\ref{thm:main}}\label{sec:family}

Fix a sufficiently large $k$ and take $q,b,t,D,r_\nu,s_\nu$ as in
Lemma~\ref{lem:orders}. Choose $2b$ distinct elements of $\FF_q$
and group them into pairs $(x_\nu,y_\nu)$, $1\le\nu\le b$. Put
\begin{align*}
 P&=\FF_q\setminus\bigcup_{\nu=1}^b\{x_\nu,y_\nu\},
   &p&=|P|=q-2b,\\
 h_\nu&=r_\nu+s_\nu,
   &h&=\sum_{\nu=1}^b h_\nu=D+4b .
\end{align*}
In particular,
\begin{equation}\label{eq:size}
           k=2p+h,\qquad h=\Theta(q^{11/20})=o(q/t).
\end{equation}

Take $E$ from Lemma~\ref{lem:weight}, with $K$ chosen large enough
in view of~\eqref{eq:orders}. In each of the $p$ columns of
$P\times\FF_q$ partition its $4b$ points of $E$ arbitrarily into
$2b$ pairs. Identify the two points in each pair and leave all other
points distinct. Each column now has $p$ points. For $i\in\Z/3\Z$ let
$G_i$ be a separate copy of the quotient, with quotient map
$\pi_i:P\times\FF_q\to G_i$. Choose a surjection $f:\FF_q\to P$
with every fibre of size at most two, which is possible since $p>q/2$.

For $\lambda=(a,d)\in\FF_q^2$ we use the notation of
Section~\ref{sec:prelim} and put
\[
  L_i(\lambda)=\{\pi_i(x,e_x(\lambda)):x\in P\},
 \qquad C_i(z)=\{\pi_i(z,w):w\in\FF_q\}\quad(z\in P).
\]
Thus $L_i(\lambda)$ is the image of the retained part of the graph
and $C_i(z)$ is a full column in $G_i$.

For each $i,\nu$ take an array $B_{i,\nu}$ from Lemma~\ref{lem:repeat}
with parameters $r_\nu,s_\nu$. Its ground set is denoted by $A_{i,\nu}$.
All these ground sets and the three grids are pairwise disjoint.
Put
\[
         R_{i,\nu}(\lambda)=
             B_{i,\nu}\big(e_{x_\nu}(\lambda),e_{y_\nu}(\lambda)\big).
\]
Our family consists of the sets
\begin{equation}\label{eq:member}
 F_i(\lambda)= L_i(\lambda)\ \cup\ C_{i+1}(f(a))\
                     \cup\ \bigcup_{\nu=1}^b R_{i,\nu}(\lambda)
   \qquad (i\in\Z/3\Z,\ \lambda=(a,d)\in\FF_q^2).
\end{equation}
We call $i$ the type of $F_i(\lambda)$.

\begin{claim}\label{cl:family}
The family $\F=\{F_i(\lambda): i\in\Z/3\Z,\ \lambda\in\FF_q^2\}$
is $k$-uniform and intersecting, and $|\F|=3q^2$.
\end{claim}

\begin{proof}
The parts in~\eqref{eq:member} are disjoint, so
$|F_i(\lambda)|=2p+h=k$. The two grids met by a member determine
its type. By Lemma~\ref{lem:weight}(i), at least $p-q^{1/3}$ points
of its graph have a unique preimage. Any two of these preimages
determine $\ell(\lambda)$, and hence $\lambda$. This proves the
cardinality assertion.

Two members of different types meet in their common grid, since one
contains a graph there and the other a column. For a common type,
equal slopes give identical columns. If the slopes differ, the two
full affine lines meet at a unique abscissa $z$. For $z\in P$ the
intersection survives in the quotient. Otherwise $z=x_\nu$ or
$z=y_\nu$ for some $\nu$, so the corresponding entries of $B_{i,\nu}$
lie in a common row or column and meet by Lemma~\ref{lem:repeat}(i).
\end{proof}

We next count incidences along the lines $\Lambda_a$ and $\Lambda_{z,w}$
of the parameter plane defined in Section~\ref{sec:prelim}.

\begin{claim}\label{cl:param}
Fix $i$ and $\nu$.
\begin{enumerate}
\item A point of $A_{i,\nu}$ belongs to $O(q^{4/5})$ members of $\F$.
It belongs to at most $40$ members $F_i(\lambda)$ as $\lambda$ ranges
over any $\Lambda_a$, or over any $\Lambda_{z,w}$ with
$z\notin\{x_\nu,y_\nu\}$.
\item As $\lambda$ ranges over $\Lambda_{x_\nu,w}$ or
$\Lambda_{y_\nu,w}$, the positions indexing $R_{i,\nu}(\lambda)$
run through the corresponding row or column of $B_{i,\nu}$ exactly once.
\item Each point of $G_i$ occurs in at most two graph sections
$L_i(\lambda)$ on $\Lambda_a$ and on $\Lambda_{z,w}$ with $z\notin P$.
On any $\Lambda_{z,w}$ a fixed column of $G_{i+1}$ occurs as the
column section of at most two members of type $i$.
\end{enumerate}
\end{claim}

\begin{proof}
The linear map
$\lambda\mapsto(e_{x_\nu}(\lambda),e_{y_\nu}(\lambda))$
has determinant $x_\nu-y_\nu\ne0$. On $\Lambda_a$ both coordinates
vary with $d$. On $\Lambda_{z,w}$ the coordinate corresponding to
an abscissa $x$ is $w+(x-z)a$. Thus both coordinates vary unless
$z=x_\nu$ or $z=y_\nu$, in which case one is constant and the other
takes every value once. This proves (i) and (ii) by
Lemma~\ref{lem:repeat}(ii).

An original grid point $(x,y)$ is on precisely the graphs with
parameters in $\Lambda_{x,y}$. Since $x\in P$, this line is distinct
from each parameter line considered in the first assertion of (iii).
Each point of $G_i$ has at most two preimages. For the last assertion,
$a$ varies bijectively on $\Lambda_{z,w}$ and $|f^{-1}(v)|\le2$
for every $v\in P$.
\end{proof}

We now show that every transversal of size at most $k$ is one of
the sets in~\eqref{eq:member}. We first use Lemma~\ref{lem:weight}
to locate almost all of the transversal in two grids. Corollary~\ref{cor:affine}
then allows us to recover a column and a graph, after which
Lemma~\ref{lem:repeat}(iii) determines the remaining points.

Let $T$ be a transversal of $\F$ of size at most $k$. We allow $T$
to contain points outside the ground set. All asymptotic statements
below hold along arbitrary sequences of such transversals as $k$
tends to infinity. Write
\[
 T_i=T\cap G_i,\qquad n_i=|T_i|,\qquad
 c_i=|\{z\in P:T_i\cap C_i(z)\ne\varnothing\}|.
\]
Let $X_i=\pi_i^{-1}(T_i)$ and let $d_i$ count those points of $T_i$
which have two preimages. Then
\begin{equation}\label{eq:lift}
 |X_i|=n_i+d_i,\qquad |X_i\cap E|=2d_i,\qquad
 \omega_E(X_i)=n_i-\tfrac12 d_i.
\end{equation}
The slopes for which the column section of a member of type $i$
misses $T$ form the set
\[
             S_i=\{a\in\FF_q:T_{i+1}\cap C_{i+1}(f(a))=\varnothing\}.
\]
Surjectivity of $f$ and the upper bound on its fibre sizes give
\begin{equation}\label{eq:slope}
              p-c_{i+1}\le |S_i|,\qquad q-|S_i|\le2c_{i+1}.
\end{equation}

\begin{claim}\label{cl:weighted}
The point set $X_i$ misses $o(q^2)$ lines of $\D(S_i)$. In particular,
if $|S_i|=\Omega(q)$ and $n_i\le3q/2$, then
\begin{equation}\label{eq:ineq}
                        n_i-\tfrac12d_i\ge q-o(q).
\end{equation}
\end{claim}

\begin{proof}
If $\ell(\lambda)\in\D(S_i)$ misses $X_i$, then $T$ misses both
grid sections of $F_i(\lambda)$. Thus some point of $T$ in an array
meets that member. By Claim~\ref{cl:param}(i) the total number of
members met by all such points is at most $O(kq^{4/5})=o(q^2)$.
For $n_i\le3q/2$ we have $|X_i|\le2n_i\le3q$. The last assertion
now follows from Lemma~\ref{lem:weight}(ii) and~\eqref{eq:lift}.
\end{proof}

Cyclically relabel the grids so that $n_2=\min_i n_i$.

\begin{claim}\label{cl:grids}
We have
\[
          n_0=q+o(q),\qquad n_1=q+o(q),\qquad
          |T\setminus(G_0\cup G_1)|=o(q),\qquad c_0=p.
\]
\end{claim}

\begin{proof}
Since $n_2\le k/3=(2/3+o(1))q$, we have $|S_2|=o(q)$.
Otherwise a subsequence on which $|S_2|=\Omega(q)$ would contradict
\eqref{eq:ineq}. By~\eqref{eq:slope}, $n_0\ge c_0\ge p-o(q)=q-o(q)$,
so $n_1\le q+o(q)$. Also $|S_1|\ge p-n_2=\Omega(q)$.
Using~\eqref{eq:ineq} for $i=1$ gives $n_1\ge q-o(q)$.
The bound $|T|\le2q+o(q)$ gives the first three assertions.

If $c_0<p$, take $a\in S_2$. None of the $q$ members of type $2$
on $\Lambda_a$ is met through its column. At most $2n_2=o(q)$
are met through the graph sections, by Claim~\ref{cl:param}(iii).
The array points of $T$ account for at most
$40|T\setminus(G_0\cup G_1)|=o(q)$ more by Claim~\ref{cl:param}(i).
This contradicts the choice of $T$.
\end{proof}

\begin{claim}\label{cl:line}
If $i\in\{0,1\}$ and $c_{i+1}=o(q)$, one of the following holds.
\begin{enumerate}
\item $C_i(z)\subseteq T_i$ for some $z\in P$.
\item For some $\lambda_*=(a_*,d_*)$ we have
\[
 L_i(\lambda_*)\subseteq T_i
       \quad\text{and}\quad T_{i+1}\cap C_{i+1}(f(a_*))\ne\varnothing.
\]
\end{enumerate}
\end{claim}

\begin{proof}
By~\eqref{eq:slope}, $|S_i|=q-o(q)$. Claims~\ref{cl:weighted}
and~\ref{cl:grids} give $d_i=o(q)$, hence $|X_i|=q+o(q)$.
There are only $q(q-|S_i|)=o(q^2)$ nonvertical lines outside
$\D(S_i)$. Since $q$ is prime, Corollary~\ref{cor:affine} gives an affine
line $\ell$ satisfying~\eqref{eq:stability} for $X_i$.

We show $\ell\cap(P\times\FF_q)\subseteq X_i$. Suppose that
$(z,w)\in\ell$ with $z\in P$ is missing from $X_i$. The $q$ full
graphs on $\Lambda_{z,w}$ are the nonvertical lines through $(z,w)$.
The points of $X_i\cap\ell$ together meet at most one of them, and
each point off $\ell$ meets at most one. Since graph sections are met
exactly when their full graphs meet $X_i$, the number of these
$q$ members met by $T$ is at most
\[
       1+|X_i\setminus\ell|+2c_{i+1}
                   +40|T\setminus(G_0\cup G_1)|=o(q).
\]
Here the last two terms follow from Claim~\ref{cl:param}, using
$z\in P$ for the array bound. This is a contradiction.

If $\ell$ is vertical, its abscissa belongs to $P$ since $\ell$ meets
$X_i$, and (i) follows. Otherwise write $\ell=\ell(\lambda_*)$.
We already have $L_i(\lambda_*)\subseteq T_i$.
Among the $q$ full graphs on $\Lambda_{a_*}$ the points of $X_i$
meet at most $1+|X_i\setminus\ell|$ in total, since these graphs are
parallel. The array points account for only $o(q)$ further members.
The common column $C_{i+1}(f(a_*))$ must therefore meet $T_{i+1}$.
\end{proof}

\begin{claim}\label{cl:force}
Suppose $L_i(\lambda_*)\subseteq T$ and $Q\subseteq T$ is a set of
$p$ points in a single grid different from $G_i$. If $Q$ meets at
most one column of $G_{i+1}$, then
\begin{equation}\label{eq:force}
       T=L_i(\lambda_*)\ \cup\ Q\ \cup\
                    \bigcup_{\nu=1}^b R_{i,\nu}(\lambda_*).
\end{equation}
\end{claim}

\begin{proof}
The graph and $Q$ are disjoint and each has size $p$, leaving at most
$k-2p=h$ points. For each $\nu$ put $W_\nu=T\cap A_{i,\nu}$.
Fix $\nu$, take $z\in\{x_\nu,y_\nu\}$ and put $w=e_z(\lambda_*)$.
Consider the $q$ members of type $i$ on $\Lambda_{z,w}$.

All their full graphs pass through $(z,w)$. Since $z\notin P$, the
retained points of $\ell(\lambda_*)$ meet only $\ell(\lambda_*)$
among these graphs. By Lemma~\ref{lem:weight}(i),
$\pi_i^{-1}(L_i(\lambda_*))$ contains at most $q^{1/3}$ additional
points, each meeting at most one of the graphs. Hence $L_i(\lambda_*)$
meets at most $1+q^{1/3}$ of the members under consideration.
The set $Q$ meets at most two, by the bound on the fibres of $f$.

Each of the remaining points outside $A_{i,\nu}$ meets at most
$40$ of these members. Indeed, a point in either relevant grid meets
at most two by Claim~\ref{cl:param}(iii). For the other arrays of
type $i$ we may use Claim~\ref{cl:param}(i), since $z$ belongs to
no other deleted pair. Points in any other part of the ground set
make no contribution. Thus $W_\nu$ misses at most
\[
               3+q^{1/3}+40h=o(q/t)
\]
of the corresponding entries of $B_{i,\nu}$, by~\eqref{eq:size} and
$q/t=q^{3/5}$. This estimate is uniform in $\nu$.

By Claim~\ref{cl:param}(ii) the two choices of $z$ give precisely
the row and column of the position defining $R_{i,\nu}(\lambda_*)$.
If $|W_\nu|\le h_\nu$, Lemma~\ref{lem:repeat}(iii) forces
$W_\nu=R_{i,\nu}(\lambda_*)$. In particular $|W_\nu|\ge h_\nu$
for every $\nu$. Since
\[
          h=\sum_\nu h_\nu\le\sum_\nu|W_\nu|
                   \le |T|-2p\le h ,
\]
equality holds for every $\nu$ and there are no other points in $T$.
This proves~\eqref{eq:force}.
\end{proof}

\begin{proof}[Proof of Theorem~\ref{thm:main}]
By Claim~\ref{cl:family} it remains to prove~\eqref{eq:def}.
Let $T$ be as above. Claim~\ref{cl:grids} gives $c_2\le n_2=o(q)$,
so we can apply Claim~\ref{cl:line} to $i=1$. If its second conclusion
holds, take any $p$ points of $T_0$ as $Q$, possible since $c_0=p$.
Claim~\ref{cl:force} then gives $T\cap G_2=\varnothing$, whereas
Claim~\ref{cl:line}(ii) requires $T$ to meet a column of $G_2$.
It follows that $T_1$ contains a full column $C_1(z)$.

Now $c_1\le1+n_1-p=o(q)$, so Claim~\ref{cl:line} applies to $i=0$.
A full column in $T_0$ would imply $c_0\le1+n_0-p=o(q)$,
contrary to $c_0=p$. Thus $T_0$ contains $L_0(\lambda_*)$ for some
$\lambda_*=(a_*,d_*)$ and $T_1$ meets $C_1(f(a_*))$.
Apply Claim~\ref{cl:force} with $Q=C_1(z)$. We obtain $T_1=C_1(z)$,
so $z=f(a_*)$ and~\eqref{eq:force} gives $T=F_0(\lambda_*)$.

Thus every transversal of size at most $k$ is a member of $\F$,
and $m(k)\le3q^2<3k^2/4$. 
\end{proof}

\section{Construction of the array}\label{sec:array}

Our aim is to construct a $q$ by $q$ array in which a row and a
column together determine their common entry even if we allow
a small number of misses. We first prove this uniqueness property
for a smaller array. Each row has its own projective plane, as does
each column. An entry consists of two lines, one from each plane.
The two lines share exactly two points after identification.
These two points will eventually determine both lines.

\subsection{A rigid random array}
\begin{lemma}
\label{lem:array}
Let $t$ tend to infinity and let $r,s\in[t,4t]$ be prime powers.
For each distinct $u\in\{r,s\}$ fix a bijection $\phi_u$ from the lines
of $\PG(2,u)$ to its points with $\phi_u(L)\in L$ for every $L$.
This is possible by Hall's theorem since the incidence graph is regular
and bipartite. Colour each point red with
probability $1/10$ and white otherwise, independently over all points
and orders. Select the lines
\[
           \LL_u=\{L:\phi_u(L)\text{ is white}\},
              \qquad n_u=|\LL_u|.
\]
For each selected line $L$, its designated white point is
$\whitept(L)=\phi_u(L)$. Assign to it a red point $\redpt(L)\in L$
so that no red point is assigned to more than $20$ lines.
Break ties by a fixed ordering. If no such assignment exists,
declare failure.

Put $I=\{1,\ldots,n_s\}$ and $J=\{1,\ldots,n_r\}$. Take disjoint
copies $U_i$ of $\PG(2,r)$ for $i\in I$ and $V_j$ of $\PG(2,s)$ for
$j\in J$. All copies of a plane inherit its colouring, selected lines
and designated points. Conditional on these data, independently in
each copy choose a uniformly random bijection indexing the selected
lines of $U_i$ by $j\in J$ as $L_{ij}$ and those of $V_j$ by $i\in I$
as $M_{ij}$.

At each position $(i,j)$ make the identifications
\begin{equation}\label{eq:identify}
            \redpt(L_{ij})=\whitept(M_{ij}),\qquad \whitept(L_{ij})=\redpt(M_{ij}).
\end{equation}
We use the same symbols for planes, lines and points in the quotient.
Writing $\pi$ for the quotient map, put
$S_{ij}=\pi(L_{ij})\cup\pi(M_{ij})$.
A set misses an entry if it is disjoint from it. Count entries by position.

With probability $1-o(1)$, uniformly in $r,s$, the construction succeeds, the array
$(S_{ij})_{i\in I,j\in J}$ has $|I|=\Theta(s^2)$ and $|J|=\Theta(r^2)$,
and the following conditions hold simultaneously.
\begin{enumerate}
\item\label{it:intersect}
Each entry has size $r+s$. Entries in a common row or column intersect.
\item\label{it:degree}
The ground set has $O(t^4)$ points and each point belongs to $O(t)$ entries.
\item\label{it:unique}
For every $i\in I$ and $j\in J$, if $|Z|\le r+s$ and $Z$ misses at most
$t/4$ entries in row $i$ and at most $t/4$ entries in column $j$,
then $Z=S_{ij}$.
\end{enumerate}
The implicit constants are absolute.
\end{lemma}

\subsection{Selecting lines and recovering a line}

\begin{claim}
\label{cl:select}
Let $u$ tend to infinity through prime powers. Fix a bijection
$\phi_u$ from the lines of $\PG(2,u)$ to its points with
$\phi_u(L)\in L$. Colour points independently red with probability
$1/10$ and white otherwise. Select precisely those lines $L$ for
which $\whitept(L)=\phi_u(L)$ is white. With probability $1-o(1)$
one can assign a red point $\redpt(L)\in L$ to each selected line
so that all the following hold.
\begin{enumerate}
\item The map $\whitept$ is a bijection onto the white points. Each red point
is the image of at most $20$ lines under $\redpt$.
\item Each point lies on at least $3(u+1)/4$ selected lines.
\item If a set of at most $8u$ points misses $m\ge100u\log u$ lines
of the plane, then at least $m/2$ of the missed lines are selected.
\end{enumerate}
\end{claim}

\begin{proof}
The white point assignment is bijective onto the white points by
construction. Since $\phi_u$ is a bijection, the selection indicators
of the lines are independent Bernoulli variables of mean $9/10$.
For a fixed line $L$ the number of red points on $L$ has distribution
$\mathrm{Bin}(u+1,1/10)$. For a fixed point $x$, the number of selected
lines through $x$ has distribution $\mathrm{Bin}(u+1,9/10)$.
In the first case $(u+1)/20$ is half the mean, and in the second
$3(u+1)/4$ is $5/6$ of the mean. Thus~\eqref{eq:low} with $\eta=1/2$
and $\eta=1/6$, respectively, bounds each failure probability by
$e^{-(u+1)/80}$. Summing over the lines and points gives a total of
at most $2(u^2+u+1)e^{-(u+1)/80}=o(1)$.

For a fixed set missing $m$ lines, the number of unselected lines
among them has distribution $\mathrm{Bin}(m,1/10)$. By~\eqref{eq:high}
with $h=m/2$, the probability that at least half are unselected is
at most $(e/5)^{m/2}$. There are at most $(u^2+u+2)^{8u}$ sets of
at most $8u$ points, since we may list their points and pad the list
with a blank symbol. The probability that (iii) fails is at most
\[
 (u^2+u+2)^{8u}(e/5)^{50u\log u}
 =\exp\bigl((16-50\log(5/e)+o(1))u\log u\bigr)=o(1).
\]
If each line has at least $(u+1)/20$ red points, any $a$ selected lines have at least
$a(u+1)/20$ incidences with red points and hence at least $a/20$
distinct red neighbours. Applying Hall's theorem with $20$ copies
of every red point gives the required assignment $\redpt$.
\end{proof}

The selection property lets us pass from a bound on missed selected
lines to a bound on all missed lines. The geometric argument can
therefore be stated for an arbitrary projective plane.

\begin{claim}
\label{cl:close}
Fix $C>0$. Let $X$ be a set of points in a projective plane of
order $u$ missing at most $Cu\log u$ lines. Then
$|X|\ge u-O_C(\log u)$. If also $|X|\le u+C\log u$, there is a
line $A$ with $|X\triangle A|=O_C((\log u)^2)$.
\end{claim}

\begin{proof}
Let $m$ count the lines disjoint from $X$. Each point lies on
$u+1$ lines, so
\[
             |X|\ge\frac{u^2+u+1-m}{u+1}=u-O(\log u).
\]
Now assume $|X|=u+O(\log u)$. Put $a_L=|X\cap L|$ and
$M=\max_L a_L$, where $L$ ranges over all lines. We have
\[
 \sum_{L:a_L>0}(a_L-1)=|X|(u+1)-(u^2+u+1-m)=O(u\log u).
\]
Counting ordered pairs of distinct points of $X$ gives
\[
     |X|(|X|-1)=\sum_L a_L(a_L-1)
                    \le M\sum_{L:a_L>0}(a_L-1).
\]
Thus $M=\Omega(u/\log u)$. Choose a line $A$ with $a_A=M$. Each point of
$A\setminus X$ lies on at least $u-(|X|-M)$ lines other than $A$
missing $X$. These lines are distinct for different points of $A$,
whence
\[
                 (u+1-M)(u-|X|+M)\le m .
\]
The second factor is $\Omega(u/\log u)$, so $u+1-M=O((\log u)^2)$.
The same bound holds for $|X|-M$.
\end{proof}

\subsection{Identifying points in different planes}

\begin{claim}
\label{cl:quotient}
Let $r,s\in[t,4t]$ be prime powers. Take disjoint planes
$U_i\cong\PG(2,r)$ for $i\in I$ and $V_j\cong\PG(2,s)$ for $j\in J$,
where $I,J$ are finite and nonempty. Select $|J|$ distinct lines
in each $U_i$ and $|I|$ in each $V_j$. In each plane colour the points
red or white. Assign each selected line $L$ a white point $\whitept(L)$
and a red point $\redpt(L)$ on it, using each white point exactly once
and each red point at most $20$ times.
Index the selected lines bijectively as $(L_{ij})_{j\in J}$ in $U_i$
and $(M_{ij})_{i\in I}$ in $V_j$. At each position identify
\[
 \redpt(L_{ij})\sim\whitept(M_{ij}),\qquad
 \whitept(L_{ij})\sim\redpt(M_{ij}).
\]
Use the same notation for planes and lines in the quotient and put
$S_{ij}=L_{ij}\cup M_{ij}$.
The quotient map is injective on each plane and each quotient point
belongs to at most $21$ planes. For every $i,j$, the only points
common to $U_i$ and $V_j$ are the two classes formed at $(i,j)$.
In particular,
\begin{equation}\label{eq:section}
          S_{ij}\cap U_i=L_{ij},\qquad S_{ij}\cap V_j=M_{ij}.
\end{equation}
Each entry has size $r+s$, and entries in a common row or column
intersect. The quotient has $O(t^4)$ points and each point occurs
in at most $21(4t+1)$ entries.
\end{claim}

\begin{proof}
Every white point is identified with precisely one red point.
Consequently each equivalence class consists of one red point,
called its label, and at most $20$ white points from planes of the
opposite kind. In $U_i$, different white points acquire labels from
different $V_j$'s, so all points of $U_i$ remain distinct. The same
holds in each $V_j$.

A class meeting both $U_i$ and $V_j$ has its red point in one of
these two planes. If it is in $U_i$, it must be $\redpt(L_{ij})$,
and if it is in $V_j$, it must be $\redpt(M_{ij})$. These two classes
are distinct and both are on both lines at $(i,j)$. This proves
\eqref{eq:section} and gives $|S_{ij}|=(r+1)+(s+1)-2=r+s$.
Entries in a common row or column meet since two lines of one
projective plane meet. Since the selected lines in each plane are distinct,
$|I|\le s^2+s+1$ and $|J|\le r^2+r+1$. The $O(t^2)$ planes have $O(t^2)$ points each.
A point occurs in at most $21$ planes and on at most $4t+1$ selected
lines in each, giving the asserted bound.
\end{proof}

A point outside $U_i$ can belong to at most $21$ entries of row $i$, one
for each column plane containing the point. The following claim bounds
the contribution of an entire line with the points of $U_i$ removed.
Put $H=\lceil(\log t)^2\rceil$.

\begin{claim}
\label{cl:cross}
Let $r,s\in[t,4t]$ be prime powers. Take disjoint planes
$U_i\cong\PG(2,r)$ for $i\in I$ and $V_j\cong\PG(2,s)$ for $j\in J$,
where $I,J$ are finite and nonempty. Select $|J|$ distinct lines
in each $U_i$ and $|I|$ in each $V_j$. In each plane colour the points
red or white. Assign each selected line $L$ a white point $\whitept(L)$
and a red point $\redpt(L)$ on it, using each white point exactly once
and each red point at most $20$ times.
Index the selected lines bijectively as $(L_{ij})_{j\in J}$ in $U_i$
and $(M_{ij})_{i\in I}$ in $V_j$. At each position identify
\[
 \redpt(L_{ij})\sim\whitept(M_{ij}),\qquad
 \whitept(L_{ij})\sim\redpt(M_{ij}).
\]
Use the same notation for planes and lines in the quotient and put
$S_{ij}=L_{ij}\cup M_{ij}$.
Suppose also that $|J|\ge 3(r^2+r+1)/4$ and
$|I|\ge 3(s^2+s+1)/4$. Choose the line indexings independently
and uniformly among all bijections in each plane. Put
$H=\lceil(\log t)^2\rceil$. With probability $1-o(1)$ as
$t\to\infty$, uniformly in the fixed data, for all $i,j$, every line
$K$ of $V_j$ and every line $A$ of $U_i$ satisfy
\begin{align}
  |\{j'\in J:(K\setminus U_i)\cap S_{ij'}\ne\varnothing\}|&\le H+1,
       \label{eq:row}\\
  |\{i'\in I:(A\setminus V_j)\cap S_{i'j}\ne\varnothing\}|&\le H+1.
       \label{eq:col}
\end{align}
\end{claim}

\begin{proof}
Write $n_s=|I|$ and $n_r=|J|$. The identifications satisfy
Claim~\ref{cl:quotient}. In particular, each quotient point has
a unique red representative, which we call its label.
Fix $i,j$ and a line $K$ of the original plane $V_j$, possibly
unselected. Expose all row bijections and the bijection in $V_j$.
This determines the labels of $K$ and the two points in $U_i\cap V_j$.
In particular, the labels in $K\setminus U_i$ are now fixed.

For $j'\ne j$, a label of $K\setminus U_i$ that occurs in $V_{j'}$
must be a red point in some $U_h$ with $h\ne i$. Indeed, a red point
of $V_j$ occurs in no other column plane. The possible occurrences
are known after the exposure, since the label must equal $\redpt(L_{hj'})$.
There are at most $20(s+1)$ such occurrences in total, counted over
all $j'\ne j$.

An occurrence in $V_{j'}$ is represented by $\whitept(M_{hj'})$.
For it to belong to $S_{ij'}$, this point must lie on $M_{ij'}$.
Conditionally on $M_{hj'}$, the line $M_{ij'}$ is uniform among the
other $n_s-1$ selected lines. The conditional probability is therefore
at most $(s+1)/(n_s-1)=O(1/t)$. By a union bound within each column,
the conditional mean of the number $Y$ of contributing columns
$j'\ne j$ is at most
\[
             20(s+1)\frac{s+1}{n_s-1}\le C
\]
for an absolute constant $C$, since $n_s\ge 3(s^2+s+1)/4$.
Given the initial exposure, each indicator depends only on the
bijection in its own column plane $V_{j'}$. The indicators are
therefore independent, although their means may differ.
By~\eqref{eq:high}, the conditional probability of $Y\ge H$ is at
most $(eC/H)^H$ for large $t$, uniformly in the exposure. This also
holds trivially if the conditional mean is zero.

There are $O(t^2)$ choices for each of $i,j,K$, and column $j$ itself
contributes at most one. Since $H=\lceil(\log t)^2\rceil$,
\[
 \log\bigl(t^6(eC/H)^H\bigr)
     =6\log t-H\log(H/(eC))\longrightarrow-\infty .
\]
A union bound gives~\eqref{eq:row} and, by the same argument with rows
and columns interchanged,~\eqref{eq:col} simultaneously with conditional
probability $1-o(1)$.
\end{proof}

\subsection{Why the row and column determine their common entry}

\begin{proof}[Proof of Lemma~\ref{lem:array}]
Apply Claim~\ref{cl:select} once for each distinct order $u\in\{r,s\}$.
With probability $1-o(1)$ the assignments exist and all the stated
selection properties hold. Counting incidences gives
\[
 n_u(u+1)\ge (u^2+u+1)\,3(u+1)/4.
\]
Thus $3(u^2+u+1)/4\le n_u\le u^2+u+1$, giving the required
dimensions. Claim~\ref{cl:quotient} gives the entry sizes,
intersections and frequency bounds for every indexing.
By Claim~\ref{cl:cross}, the bounds \eqref{eq:row} and \eqref{eq:col}
hold with conditional probability $1-o(1)$ uniformly in these data.
Fix an outcome with all these properties and put $H=\lceil(\log t)^2\rceil$.

\smallskip\noindent\emph{Finding two lines.}
Fix $i,j$ and let $|Z|\le r+s$. Suppose $Z$ misses at most $t/4$
entries in row $i$ and at most $t/4$ in column $j$.
Put $X=Z\cap U_i$ and $Y=Z\cap V_j$.
The points of $Z\setminus U_i$ meet at most $21|Z|=O(t)$ entries
of row $i$. By~\eqref{eq:section}, $X$ misses only $O(t)$ selected
lines of $U_i$. Similarly, $Y$ misses only $O(t)$ selected lines
of $V_j$. Since $|X|,|Y|\le8t$, the selection property applies
in each plane. If $X$ missed at least $100r\log r$ lines in all,
it would miss at least $50r\log r$ selected lines, contradicting
the $O(t)$ bound. The same argument applies to $Y$.
Claim~\ref{cl:close} gives $|X|\ge r-O(\log t)$ and
$|Y|\ge s-O(\log t)$. Since the planes share only two points,
\[
                |X|+|Y|\le |Z|+2\le r+s+2
\]
so both lower bounds are sharp up to $O(\log t)$. In particular,
$|Z\setminus(U_i\cup V_j)|=O(\log t)$. Applying the second part of
Claim~\ref{cl:close}, we find lines $A$ in $U_i$ and $B$ in $V_j$ with
\[
                 |X\triangle A|+|Y\triangle B|=O(H).
\]

\smallskip\noindent\emph{Recovering every point of the two lines.}
We can now improve the bound on the number of entries of row $i$
met by $Z\setminus U_i$. By~\eqref{eq:row}, $B\setminus U_i$ meets
at most $H+1$ such entries. Apart from points on $B$, only $O(H)$
points of $Z\setminus U_i$ remain, each meeting at most $21$ entries.
Thus $Z\setminus U_i$ meets only $O(H)$ entries of the row.

If $z\in A\setminus X$, at least $3(r+1)/4-1$ selected lines through
$z$ differ from $A$. At most $|X\setminus A|$ of these meet $X$, since
each point off $A$ determines just one line with $z$. Consequently
$Z$ misses at least $3(r+1)/4-1-O(H)>t/4$ entries in row $i$,
a contradiction. Hence $A\subseteq X$. Using~\eqref{eq:col} in
the same way yields $B\subseteq Y$. 

\smallskip\noindent\emph{Identifying the entry.}
Since the planes have only two common points,
\[
           r+s\ge |Z|\ge |A\cup B|\ge(r+1)+(s+1)-2=r+s .
\]
Equality forces both points of $U_i\cap V_j$ onto both lines.
They determine $L_{ij}$ in $U_i$ and $M_{ij}$ in $V_j$, whence
$Z=A\cup B=S_{ij}$.
\end{proof}

\subsection{Repeating rows and columns}
\begin{proof}[Proof of Lemma~\ref{lem:repeat}]
Continue the random construction of Lemma~\ref{lem:array} with
$t=q^{2/5}$. If the first stage fails to satisfy the conclusions
of that lemma, stop and declare failure. Otherwise, conditional on
the entire first stage, choose maps
$\rho:\FF_q\to I$ and $\sigma:\FF_q\to J$ with all $2q$ values
independent and uniform in their respective ranges. Define
\[
                       B(u,v)=S_{\rho(u),\sigma(v)}.
\]
By Lemma~\ref{lem:array}, the first stage satisfies all its conclusions
with probability $1-o(1)$. In the following estimates we condition on
any such outcome. All estimates are uniform over these outcomes.
Condition (i) is immediate. For $i\in I$ the fibre size
$|\rho^{-1}(i)|$ has distribution $\mathrm{Bin}(q,1/|I|)$, and for
$j\in J$ the corresponding distribution is $\mathrm{Bin}(q,1/|J|)$.
In either case the mean is $\mu=\Theta(q/t^2)=\Theta(q^{1/5})$.
For any one of these fibre sizes $Y$, Lemma~\ref{lem:tail} gives
\[
 \Pr(Y\notin[\mu/2,2\mu])
 \le e^{-\mu/8}+e^{-\mu}(e/2)^{2\mu}
 =e^{-\mu/8}+e^{-(2\log 2-1)\mu}.
\]
Summing over $|I|+|J|=O(q^{4/5})$ fibres gives a failure probability
of $O(q^{4/5}e^{-cq^{1/5}})=o(1)$ for some absolute $c>0$.
Thus with high probability every fibre size lies between
$c_1q/t^2$ and $c_2q/t^2$ for some absolute constants $0<c_1<c_2$.
On this event the total number of occurrences of any point is at most
\[
          O(t)(c_2q/t^2)^2=O(q^2/t^3)=O(q^{4/5}).
\]
Each missed entry in an original row gives at least $c_1q/t^2$
missed positions in a copy of that row, and likewise for columns.
Hence a set missing at most $\gamma q/t$ positions in the repeated
row misses at most
\[
       \frac{\gamma q/t}{c_1q/t^2}=\frac{\gamma}{c_1}t
\]
entries of the original row. The same holds for columns. Taking
$\gamma=c_1/4$, we obtain (iii) from Lemma~\ref{lem:array}(iii).

For the line bound we still condition on the first stage, but impose
no restriction on the fibre sizes of $\rho$ and $\sigma$. Along a fixed line
where both coordinates vary, each coordinate takes every value once.
Consequently the $q$ sampled cells are independent uniform elements
of $I\times J$. By Lemma~\ref{lem:array}(ii), the probability that
a given point occurs in one sampled cell is at most $Ct^{-3}$, since
it occurs in $O(t)$ of the $\Theta(t^4)$ cells. Its number $Y$ of
occurrences along the line has mean at most $Cq/t^3=Cq^{-1/5}$.
By~\eqref{eq:high},
\[
          \Pr(Y\ge40)\le(eCq^{-1/5}/40)^{40}=O(q^{-8}).
\]
There are $q(q-1)$ lines on which both coordinates vary and
$O(t^4)=O(q^{8/5})$ points in the ground set. The union bound gives
$O(q^{2+8/5-8})=O(q^{-22/5})=o(1)$ for the probability of any
such event. Adding the failure probabilities for the fibre sizes
and the first stage shows that the resulting array satisfies
(i)--(iii) with probability $1-o(1)$, proving existence.
\end{proof}

The exponents in Lemma~\ref{lem:orders} ensure both $q/t^3=q^{-1/5}$, used in the last
estimate, and $D=o(q/t)$, needed when applying Lemma~\ref{lem:repeat}(iii)
to a transversal.

\section{Proof of the weighted estimate}\label{sec:weight}

We now prove Lemma~\ref{lem:weight}. Recall that $\D(S)$ is the
family of affine lines with slopes in $S$ and that
$\omega_E(X)=|X|-\tfrac34|X\cap E|$.
We count subsets of $X$ obtained by a greedy ordering. The families
of subsets in the next claim depend only on $q,S$ and $\eps$.
This will allow us to choose $E$ after the count.

\begin{claim}\label{cl:count}
Fix $0<\eps<1/10$ and let $w=\lfloor(1-3\eps)q\rfloor$.
There exists $\delta=\delta(\eps)>0$ with the following property.
For all sufficiently large $q$ and each $S\subseteq\FF_q$ with
$|S|\ge\eps q$ there are families
$\mathcal Y_m\subseteq\binom{\FF_q^2}{m}$, $w\le m\le3q$, such that
\begin{equation}\label{eq:count}
                  |\mathcal Y_m|\le\exp(O_\eps(q))\,q^{m-w}.
\end{equation}
Every $X\subseteq\FF_q^2$ of size at most $3q$ missing at most
$\delta q^2$ lines of $\D(S)$ contains a member of some $\mathcal Y_m$.
\end{claim}

\begin{proof}
Set $J=\lceil4/\eps\rceil$, $\delta_j=\eps^{j+1}$ for $0\le j\le J$,
and $\delta=\delta_J$. Given such an $X$, order its points greedily,
at each step choosing a remaining point of $X$ that meets the largest
number of lines of $\D(S)$ still uncovered. Let $m_j$ be the first
time at which at most $\delta_jq^2$ lines remain uncovered. Since
$m_J\le 3q$, some $j<J$ satisfies $m_{j+1}-m_j\le\eps q$.
Write $m=m_j$ and $\ell=m_{j+1}$. Each point meets exactly $|S|$
lines of $\D(S)$, and after $\ell$ steps at most
$\eps^2q^2\le\eps|\D(S)|$ remain uncovered. Thus
\[
              \ell\ge(1-\eps)q,\qquad m\ge(1-2\eps)q\ge w.
\]
Let $\mathcal Y_m$ consist of all sets of the first $m$ points obtained
in this way, allowing all admissible $X$, all choices in ties and
all eligible $j$.

Consider a time $d$ with $m-w\le d<m$, and let $U$ be the number of
lines still uncovered after $d$ choices. We have $U>\delta_jq^2$.
The next $\ell-d\le(1-2\eps)q$ points cover all but at most
$\delta_{j+1}q^2<\eps U$ of these lines. Since all of these points
are available at time $d$, the greedy choice then meets at least
\begin{equation}\label{eq:gain}
            \frac{(1-\eps)U}{(1-2\eps)q}\ge (1+\eps)U/q
\end{equation}
of the uncovered lines.

For any collection of $U$ affine lines, let $d_z$ be the number
through $z\in\FF_q^2$. Two distinct lines meet in at most one point,
so $\sum_z d_z(d_z-1)\le U(U-1)$. Since $\sum_z d_z=qU$, we obtain
\begin{equation}\label{eq:variance}
       \sum_z(d_z-U/q)^2=\sum_zd_z^2-U^2\le qU .
\end{equation}
Consequently, if $U\ge\delta q^2$, the number of points with
$d_z\ge (1+\eps/2)U/q$ is at most
$4q^3/(\eps^2U)\le4q/(\eps^2\delta)$.

We now count the possible sets of the first $m$ points.
The first $m-w$ can be specified as an unordered set in at most
\[
        \binom{q^2}{m-w}\le q^{m-w}\frac{q^{m-w}}{(m-w)!}
                                  \le e^q q^{m-w}
\]
ways. Partition the remaining $w$ choices into consecutive blocks of
$\lfloor\eps\delta q/4\rfloor$ choices, allowing a shorter last block.
There are $O_\eps(1)$ blocks. If a block begins with $U_0$ uncovered
lines, then $U_0\ge\delta q^2$ and $U\ge(1-\eps/4)U_0$ throughout
the block, since each step covers at most $q$ lines.
Degrees in the uncovered lines can only decrease. By~\eqref{eq:gain},
every point chosen in this block had degree at least
\[
       (1+\eps)(1-\eps/4)U_0/q\ge(1+\eps/2)U_0/q
\]
at the beginning of the block. By~\eqref{eq:variance} these points
belong to a set of $O_\eps(q)$ candidates determined by the lines
uncovered at that time. There are at most $\exp(O_\eps(q))$ choices
for the unordered subset chosen in the block. Its order is immaterial
since the subset alone determines the new set of uncovered lines.
Multiplying the bounds proves~\eqref{eq:count}.
\end{proof}

\begin{proof}[Proof of Lemma~\ref{lem:weight}]
Independently in each column of $P\times\FF_q$, choose a uniform
$4b$-subset. Let $E$ be their union. A fixed nonvertical line $L$
meets each of the $q-2b$ retained columns in one point. Each such
point is selected with probability $4b/q$, independently across
columns. Thus $|L\cap E|$ has distribution $\mathrm{Bin}(q-2b,4b/q)$
and mean at most $4b\le4Kq^{3/20}$. By~\eqref{eq:high} and a union
bound over the $q^2$ nonvertical lines, the probability that (i)
fails is at most
\[
 q^2\left(\frac{4eKq^{3/20}}{q^{1/3}}\right)^{q^{1/3}}
 =q^2\bigl(4eKq^{-11/60}\bigr)^{q^{1/3}}=o(1).
\]

For a fixed $Z\subseteq\FF_q^2$, put
$z_x=|Z\cap(\{x\}\times\FF_q)|$. The event $Z\subseteq E$ is
impossible if $Z$ meets a deleted column or some $z_x>4b$.
Otherwise, sampling without replacement within columns gives
\[
 \Pr(Z\subseteq E)
 =\prod_{x\in P}\frac{\binom{q-z_x}{4b-z_x}}{\binom{q}{4b}}
 =\prod_{x\in P}\prod_{j=0}^{z_x-1}\frac{4b-j}{q-j}
 \le (4b/q)^{|Z|}.
\]
Since $4b/q\le4Kq^{-17/20}\le q^{-4/5}$ for sufficiently large
$q$, in all cases we have
\begin{equation}\label{eq:sample}
      \Pr(Z\subseteq E)\le(4b/q)^{|Z|}\le q^{-4|Z|/5}.
\end{equation}

Fix $0<\eps<1/10$ and take $w,\delta$ as in Claim~\ref{cl:count}.
Suppose some $S$ of size at least $\eps q$ and some $X$ of size at
most $3q$ satisfy
\[
     |\{L\in\D(S):L\cap X=\varnothing\}|\le\delta q^2,
         \qquad \omega_E(X)<(1-4\eps)q .
\]
By the claim, $X$ contains some $Y\in\mathcal Y_m$. The weight is
increasing under inclusion, so $\omega_E(Y)<(1-4\eps)q$.
Writing $z=|Y\cap E|$, we obtain
\begin{equation}\label{eq:exponent}
 m-w-\tfrac45z
 \le m-\tfrac34 z-(1-3\eps)q+1<-\eps q+1 .
\end{equation}
For fixed $S,m$, there are at most $\exp(O_\eps(q))q^{m-w}$ choices
of $Y$, and at most $2^{3q}$ choices of $Z\subseteq Y$ to serve as
$Y\cap E$. For each such choice with $|Z|=z$ as in~\eqref{eq:exponent}
we bound its probability by~\eqref{eq:sample}. Summing also over
$m$ and the at most $2^q$ choices of $S$, the probability of any
such exception is at most
\begin{align*}
 &(3q+1)2^q\,\exp(O_\eps(q))\,2^{3q}
        \max_{m,z} q^{m-w-4z/5}\\
 &\hspace{25mm}\le \exp(O_\eps(q))\,q^{-\eps q+1}=o(1),
\end{align*}
where the maximum is over the admissible pairs satisfying
\eqref{eq:exponent}. Indeed, the logarithm of the last bound is
$O_\eps(q)-(\eps q-1)\log q$, which tends to $-\infty$.

The probability bounds are uniform in $b$ and $P$ for fixed $K$.
Thus for each integer $N\ge11$ and all $q\ge Q_N(K)$ we can satisfy (i) and
the weight bounds simultaneously for $\eps=1/n$, $11\le n\le N$. Take the
thresholds strictly increasing and for each $q$ choose $E$ using
the largest $N$ with $Q_N(K)\le q$. Along any sequence as in (ii), for
each sufficiently large fixed $n$ we eventually have $|S|\ge q/n$
and at most $\delta(1/n)q^2$ missed lines. Thus
$\omega_E(X)\ge(1-4/n)q$ eventually for every such $n$, proving
\eqref{eq:weight}.
\end{proof}

\end{document}